\documentclass[11pt]{article}
\usepackage{times}
\usepackage{booktabs}
\usepackage{pifont}
\usepackage{floatrow}
\usepackage{caption}
\usepackage{mathrsfs}
\usepackage{amsmath}
\usepackage{amsfonts,amsthm,amssymb,mathrsfs,bbding}
\usepackage{txfonts}
\usepackage{tikz}
\usetikzlibrary{positioning}
\usepackage{enumitem}
\usepackage{amsmath}
\usepackage{graphics,multicol}
\usepackage{graphicx}
\usepackage{color}
\usepackage{amssymb}
\usepackage{caption}
\usepackage{cite}
\usepackage{latexsym,bm}
\usepackage{indentfirst}
\usepackage{color}
\usepackage[colorlinks=true,anchorcolor=blue,filecolor=blue,linkcolor=blue,urlcolor=blue,citecolor=blue]{hyperref}
\usepackage{extarrows}
\usepackage{cite}
\usepackage{latexsym,bm}
\usepackage{mathtools}
\evensidemargin=\oddsidemargin\topmargin=-1.5cm

\newtheorem{thm}{Theorem}[section]

\newtheorem{lem}{Lemma}[section]

\theoremstyle{definition}

\addtocounter{section}{0}
\makeatletter
\def\@seccntDot{.}
\def\@seccntformat#1{\csname the#1\endcsname\@seccntDot\hskip 0.5em}
\renewcommand\section{\@startsection{section}{1}{\z@}%
	{18\p@ \@plus 6\p@ \@minus 3\p@}%
	{9\p@ \@plus 6\p@ \@minus 3\p@}%
	{\large\bfseries\boldmath}}
\renewcommand\subsection{\@startsection{subsection}{2}{\z@}%
	{12\p@ \@plus 6\p@ \@minus 3\p@}%
	{3\p@ \@plus 6\p@ \@minus 3\p@}%
	{\bfseries\boldmath}}
\renewcommand\subsubsection{\@startsection{subsubsection}{3}{\z@}%
	{12\p@ \@plus 6\p@ \@minus 3\p@}%
	{\p@}%
	{\bfseries\boldmath}}
\makeatother
\newcommand{\keywords}[1]{%
  \par\medskip
  \noindent{\small\textbf{Keywords:} #1\par}
}

\newcommand{\msc}[1]{%
  \par\smallskip
  \noindent{\small\textbf{MSC:} #1\par}
  \medskip
}
\author{
    Wenjing Hu\thanks{School of Mathematics and
    Statistics, Hubei Normal University, Huangshi 435002, P.R. China. E-mail: \texttt{2401213477@qq.com}.}
	\and
    Ping Wang\thanks{School of Mathematics and
    Statistics, Hubei Normal University, Huangshi 435002, P.R. China. E-mail: \texttt{2966008357@qq.com}.}
	\and
	Hechao Liu\thanks{Corresponding author. School of Mathematics and
    Statistics, Hubei Normal University, Huangshi 435002, P.R. China. E-mail: \texttt{hechaoliu@yeah.net}.}
	\and
	Zenan Du\thanks{School of Mathematics and Statistics, Shanxi University, Shanxi 030006, P.R. China E-mail: \texttt{duzn@sxu.edu.cn}.}
}
\title{A signless Laplacian spectral radius condition for $(k+1)$-connected fractional $k$-factor-critical graphs with given minimum degree to be $k$-factor-critical}
\begin{document}
\maketitle
\begin{abstract}
Let $G$ be a graph of order $n$. The graph $G$ is called $k$-factor-critical if after deleting any $k$ vertices, the remaining graph has a perfect matching. It is called fractional $k$-factor-critical if after deleting any $k$ vertices, the remaining graph has a fractional perfect matching. Since every $k$-factor-critical graph is fractional $k$-factor-critical, it is natural to ask when the converse holds. In this paper, we investigate this problem for $(k+1)$-connected graphs with fractional $k$-factor-criticality. Let $\delta$ be the minimum degree of $G$. We establish a sufficient condition in terms of the signless Laplacian spectral radius $q(G)$. More precisely, if $n \geq \max \left\{2160\delta+9,\left\lfloor\frac{\delta^3+3\delta^2+5\delta+9}{2}\right\rfloor+1\right\}$, where $\delta$ is the minimum degree of $G$, $k\geq 1$ is an integer and $n\equiv k\pmod{2}$, and $q(G)\geq q\left(K_\delta\vee\left(K_{n-2\delta+k-3}\cup K_3\cup(\delta-k)K_1\right)\right)$, then $G$ is $k$-factor-critical, unless
$G\cong K_\delta\vee\left(K_{n-2\delta+k-3}\cup K_3\cup(\delta-k)K_1\right)$.
\end{abstract}

\msc{05C35, 05C50}
\section{Introduction}
All graphs in this paper are assumed to be finite, undirected and simple. For a graph $G$, we denote its vertex set and edge set by $V(G)$ and $E(G)$. And we denote the order and size of $G$ by $|V(G)|$ and $|E(G)|$. Let $d_G(v)=|N_G(v)|$ be the degree of $G$ where $N_G(v)=\{u \in V(G)\mid uv\in E(G)\}$. Let $\delta(G)$ (or simply $\delta$) be the minimum degree of $G$. The number of isolated vertices and the number of odd components of $G$ are denoted by $i(G)$ and $o(G)$. For two vertex-disjoint graphs $G_1$ and $G_2$, let $G_1\cup G_2$ denote their disjoint union. And let $G_1 \vee G_2$ denote their join, which is obtained from $G_1 \cup G_2$ by adding all edges between $V(G_1)$ and $V(G_2)$. A graph $G$ is connected if any two vertices of $G$ are joined by a path. For an integer $t \geq 1$, a connected graph $G$ is called $t$-connected if it has more than $t$ vertices and remains connected whenever fewer than $t$ vertices are removed.

Let $G$ be a graph with vertex set $V(G) = \{v_1, v_2, \ldots, v_n\}$. Let $A(G)=(a_{uv})_{n\times n}$ be the adjacency matrix of $G$, where $a_{uv}=1$ if $u$ and $v$ are adjacent, and $a_{uv}=0$ otherwise. Let $D(G)=\mathrm{diag}\{d_G(v)\mid v\in V(G)\}$ be the diagonal matrix of vertex degrees. The signless Laplacian matrix of $G$ is
$ Q(G)=D(G)+A(G)$. Its largest eigenvalue is called the signless Laplacian spectral radius, and is denoted by $q(G)$. For a vector $x=(x_v)_{v\in V(G)}$, we have
\begin{equation}
\mathbf{x}^TQ(G)\mathbf{x}=\sum_{uv\in E(G)}(x_u+x_v)^2.\tag{1.1}\label{eq1}
\end{equation}

In particular, if $G'$ is obtained from $G$ by adding at least one edge, where $G$ is connected, then $q(G') > q(G)$. Indeed, let $\mathbf{x}$ be the Perron vector of $Q(G)$ corresponding to $q(G)$. By the Perron-Frobenius theorem, $\mathbf{x}$ is strictly positive since $G$ is connected. From \eqref{eq1}, we have $q(G) = \mathbf{x}^T Q(G)\mathbf{x}$. Every added edge $uv$ contributes a strictly positive term $(x_u + x_v)^2 > 0$. Therefore, $\mathbf{x}^T Q(G')\mathbf{x} > \mathbf{x}^T Q(G)\mathbf{x} = q(G)$. By the Rayleigh quotient principle, we have $q(G') \geq \mathbf{x}^T Q(G')\mathbf{x} > q(G)$.

A matching in $G$ is a set of edges no two of which share a common vertex. A matching is called perfect if it covers every vertex of G. A fractional matching of a graph $G$ is a function $f: E(G)\to[0,1]$ such that for every vertex $v\in V(G)$, $\sum_{e\in \Gamma_G(v)} f(e)\le 1$, where $\Gamma_G(v)$ denotes the set of edges of $G$ incident with $v$ (briefly denoted by $\Gamma(v)$). If for every vertex $v\in V(G)$, $\sum_{e\in \Gamma_G(v)} f(e)=1$, then $f$ is called a fractional perfect matching of $G$. A graph $G$ is called $k$-factor-critical if after deleting any $k$ vertices the remaining subgraph still has a perfect matching. A graph $G$ is fractional $k$-factor-critical if after deleting any $k$ vertices the remaining subgraph still has a fractional perfect matching.  Clearly, if $G$ is $k$-factor-critical, then it must be fractional $k$-factor-critical, but the reverse implication does not hold in general. This raises a fundamental question which is under what additional conditions a fractional $k$-factor-critical graph is necessarily $k$-factor-critical.

The existence of perfect matchings is a fundamental topic in matching theory. From
a spectral viewpoint, Brouwer and Haemers \cite{brouwer2005} established several sufficient conditions for a graph to contain a perfect matching. These results stimulated further research on sufficient conditions for perfect matchings using graph invariants such as the size, the adjacency spectral radius and other spectral parameters. The study of graphs that retain a perfect matching after the deletion of vertices led to the notions of factor-critical and bicritical graphs, introduced by Gallai \cite{gallai1963} and Lovasz \cite{lovasz1972}, respectively. For $k$-factor-critical graphs, Zhang and Fan \cite{zhang2024} obtained sufficient conditions in terms of the size and the adjacency spectral radius. Zheng et al.\cite{zheng2024} further established sufficient conditions involving the size, the signless Laplacian spectral radius and the distance spectral radius for connected graphs with prescribed minimum degree. More recently, Ma, van Dam and Wang \cite{ma2026} obtained size and spectral-radius conditions for $k$-factor-criticality in $t$-connected graphs. Jia, Fan and Liu\cite{jia2026} subsequently proved a tight sufficient condition in terms of the adjacency spectral radius for a connected graph with fractional $k$-factor-criticality to be $k$-factor-critical. In related work, Zhong and Lu \cite{zhong2026}  obtained size and adjacency spectral-radius conditions for $(k + 1)$-connected graphs
with fractional k-factor-criticality. These results suggest studying analogous sufficient
conditions involving the signless Laplacian spectral radius under the same structural
assumptions.

Motivated by the above work, in this paper we study sufficient conditions for $k$-factor-criticality in $(k+1)$-connected graphs which are fractional $k$-factor-critical. We give a sufficient condition in terms of the signless Laplacian spectral radius $q(G)$. Our main result is stated as follows.
\begin{thm}
Let $G$ be a $(k+1)$-connected graph with fractional $k$-factor-criticality of order $n \geq \max\{2160\delta + 9, \left\lfloor \frac{\delta^3 + 3\delta^2 + 5\delta + 9}{2} \right\rfloor + 1\}$, where $\delta$ is the minimum degree of $G$, $k \geq 1$ is an integer and $n \equiv k \pmod{2}$. If
\begin{center}
$q(G) \geq q(K_{\delta} \vee (K_{n-2\delta+k-3} \cup K_3 \cup (\delta - k)K_1))$,
\end{center}
then $G$ is $k$-factor-critical unless $G \cong K_{\delta} \vee (K_{n-2\delta+k-3} \cup K_3 \cup (\delta-k)K_1)$.
\end{thm}
\section{Preliminaries}
\begin{lem}\label{lem1}\cite{favaron1996}
Let $G$ be a graph of order $n$ and let $k \geq 1$ be an integer with $n \equiv k \pmod{2}$. Then $G$ is $k$-factor-critical if and only if $o(G - S) \leq |S| - k$
for every subset $S \subseteq V(G)$ with $|S| \geq k$.
\end{lem}

\begin{lem}\label{lem2}\cite{ma2002}
Let $G$ be a graph of order $n$ and let $k \geq 1$. Then $G$ is fractional $k$-factor-critical if and only if $i(G - S) \leq |S| - k$
for every subset $S \subseteq V(G)$ with $|S| \geq k$.
\end{lem}

\begin{lem}\label{lem3}
Let $k\geq1$ and $n=\sum_{i=1}^{t}n_{i}+s$ with $s\geq k+1$. If $n_1\geq n_2\geq\cdots\geq n_t\geq p\geq1$, $n_2\geq3$ and $t\geq s-k+2$, then
\begin{center}
$q(K_s \vee (K_{n_1} \cup K_{n_2} \cup \cdots \cup K_{n_t})) \leq q(K_s \vee (K_ {n - s - (s - k)p - 3} \cup K_3 \cup (s - k)K_p))$.
\end{center}\
 with equality if and only if $n_1=n - s - (s - k)p - 3$.
\end{lem}
\begin{proof}
Let $F=K_s \vee (K_{n_1} \cup K_{n_2} \cup \cdots \cup K_{n_t})$ and $N=n - s - (s - k)p - 3$. Let $C_j$ be the vertex set of $K_{n_j}$ for $1\leq j\leq t$. Let $\mathbf{x}$ be the Perron vector of $Q(F)$ corresponding to $q(F)$. By symmetry, the Perron vector $\mathbf{x}$ takes the same values on all vertices belonging to the same part. Thus let $x_u=x_0$ for all $u \in V(K_s)$ and $x_u = x_j$ for all $u \in C_j$, where $1\leq j\leq t$.

From $n_1 \geq n_2 \geq 3$ and $n_j \geq p$ for every $j \geq 3$ we have $n_{2}+n_{3}+\cdots+n_{t}\geq3+(t-2)p$. Since $t\geq s - k + 2$, we obtain $n_{2}+n_{3}+\cdots+n_{t}\geq 3+(s-k)p$, then $n-s-n_{1}\geq 3+(s-k)p$.
Thus $N\geq n_1$.

If $N=n_1$, then necessarily
       \begin{center}
        $t=s-k+2,\qquad n_2=3,\qquad n_3=\cdots=n_t=p$,
       \end{center}
and hence
      \begin{center}
       $F=K_s\vee\left(K_N\cup K_3\cup(s-k)K_p\right)$.
      \end{center}

So we have $q(F)=q(K_s \vee (K_N \cup K_3 \cup (s - k)K_p))$. Next we may assume $N>n_1$ and prove the strict inequality
        \begin{center}
        $q(F)<q(K_s \vee (K_N \cup K_3 \cup (s - k)K_p))$.
        \end{center}

For a vertex $x_j$ in $C_j$, from $Q(F)\mathbf{x}=q(F)\mathbf{x}$ we obtain that
\begin{center}
$q(F)x_j=(s+n_j-1)x_j+sx_0+(n_j-1)x_j=sx_0+(s+2n_j-2)x_j$.
\end{center}\
Equivalently,
      \begin{center}
       $ (q(F)-s-2n_j+2)x_j=sx_0$.
      \end{center}

Therefore $n_1\geq n_2\geq\cdots\geq n_t$ implies $x_1\geq x_2\geq\cdots\geq x_t$ since $x_0,x_j>0$ and $(q(F)-s-2n_j+2)x_j>0$. In particular, $x_1\geq x_j$ for $j = 2,\dots, t$.

Let the vertex set of $F$ be partitioned as
\[
V(F)=V(K_s)\cup C_1\cup C_2\cup\cdots\cup C_t,
\]
where $V(K_s)=\{v_1,v_2,\ldots,v_s\}$ and $C_j=V(K_{n_j})=\{u_{j,1},u_{j,2},\ldots,u_{j,n_j}\}$ for $1\le j\le t$. Define the edge set

\begin{align*}
E_1=&\{u_{2,i}u_{2,l}\mid 1\le i\le 3,\ 4\le l\le n_2\}\\
&\cup \{u_{j,i}u_{j,l}\mid 1\le i\le p,\ p+1\le l\le n_j,\ 3\leq j\leq s-k+2\},\\
E_2=&\{u_{1,i}u_{j,l}\mid 1\le i\le n_1,\ 3\le j\le s-k+2,\ p+1\le l\le n_j\}\\
&\cup \{u_{1,i}u_{2,l}\mid 1\le i\le n_1,\ 4\le l\le n_2\}\\
&\cup \{u_{1,i}u_{j,l}\mid 1\le i\le n_1,\ 1\le l\le n_j,\ s-k+3\leq j\leq t\},\\
E_3 =& \{uv \mid u \in M_i, v \in M_j, 2 \leq i < j \leq t\},
\end{align*}
where
\[
M_2=\{u_{2,l}\mid 4\le l\le n_2\},\quad
M_j=\{u_{j,l}\mid p+1\le l\le n_j\}\ (3\le j\le s-k+2),\quad
M_j=C_j\ (s-k+3\leq j\leq t).
\]
It is straightforward to check that
\[
F' = F + E_2 + E_3 - E_1
\]
and
\[
F' \cong K_s\vee (K_N\cup K_3\cup (s-k)K_p),
\]
where
\[
N=n_1+\sum_{2\leq j\leq t}|M_j|=n-s-3-(s-k)p=n-s-(s-k)p-3.
\]
It remains to show that $q(F')>q(F)$.

Since $N>n_1$, at least one vertex is moved. Consider a moved vertex originally belonging to $C_j$. If $j=2$, then three incident edges are deleted and $n_1$ incident edges to $C_1$ are added. Since a moved vertex exists only when $n_2>3$, in this case $n_1\ge n_2>3$. Since $x_1\geq x_j$ for any integer $2\leq j\leq t$, from \eqref{eq1} we have
\begin{align*}
\mathbf{x}^T\bigl(Q(F')-Q(F)\bigr)\mathbf{x}
        &=
        \sum_{uv\in E(F')\setminus E(F)}(x_u+x_v)^2
        -
        \sum_{uv\in E(F)\setminus E(F')}(x_u+x_v)^2\\
        &\geq
        n_1(x_2+x_1)^2-3(x_2+x_2)^2\\
        &\geq (n_1-3)(2x_2)^2\\
        &>0.
\end{align*}

If $3\le j\le s-k+2$, then $p$ incident edges are deleted and $n_1$
incident edges to $C_1$ are added. A moved vertex exists only when
$n_j>p$, and hence $n_1\ge n_j>p$. Thus
\begin{align*}
\mathbf{x}^T\bigl(Q(F')-Q(F)\bigr)\mathbf{x}
        &=
        \sum_{uv\in E(F')\setminus E(F)}(x_u+x_v)^2
        -
        \sum_{uv\in E(F)\setminus E(F')}(x_u+x_v)^2\\
        &\geq n_1(x_j+x_1)^2-p(2x_j)^2\\
        &\geq (n_1-p)(2x_j)^2\\
        &>0.
\end{align*}

If $j>s-k+2$, no vertex of $C_j$ is kept, so no edge is deleted when the
vertices of $C_j$ are moved and at least one edge to $C_1$ is added. Clearly $\mathbf{x}^T\bigl(Q(F')-Q(F)\bigr)\mathbf{x}>0$. Therefore
\begin{center}
$q(F')\geq \mathbf{x}^TQ(F')\mathbf{x}>\mathbf{x}^TQ(F)\mathbf{x}=q(F)$.
\end{center}

We complete the proof of Lemma \ref{lem3}.
\end{proof}

\begin{lem}\label{lem4}
Let $k\ge 1$, $\delta\ge k+1$ and $n\ge 2160\delta+9$. If for every integer
$s$ satisfying $\delta+1\le s\le \frac{n+k-6}{2}$, then
\begin{center}
$q(K_s\vee\left(K_{n-2s+k-3}\cup K_3\cup(s-k)K_1\right))<q(K_{\delta}\vee(K_{n-2\delta+k-3}\cup K_{3}\cup(\delta-k)K_{1}))$.
\end{center}
\end{lem}
\begin{proof}
Let $F_s=K_s\vee\left(K_{n-2s+k-3}\cup K_3\cup(s-k)K_1\right)$ and $H=K_{\delta}\vee(K_{n-2\delta+k-3}\cup K_{3}\cup(\delta-k)K_{1})$. Let $a=n-2s+k-3$, $r=s-k$ and $h=s-\delta$.
Then $a\ge 3$, $r\ge \delta+1-k$ and $h\ge 1$. Let $\mathbf{x}$ be the Perron vector of $Q(F_s)$ corresponding to $q(F_s)$. By symmetry, the Perron vector $\mathbf{x}$ takes the same values on all vertices belonging to the same part. By symmetry, let
\[
\begin{cases}
x_u=x_1=1\ (u\in V(K_s))\\
        x_u=x_2\ (u\in V(K_a))\\
        x_u=x_3\ (u\in V(K_3))\\
        x_u=x_4\ (u\in V(rK_1).
\end{cases}
\]

For any vertex $v\in V(K_s)$, we have
\begin{align*}
q(F_s)x_v&=(n-1)x_1+(s-1)x_1+ax_2+3x_3+rx_4\\
&=(n+s-2)+ax_2+3x_3+rx_4\\
&>n+s-2.
\end{align*}

So $q(F_s)>n+s-2$ since $x_v=1$. Also $q(F_s)< q(K_n)=2n-2$ since $F_s$ is a proper subgraph of $K_n$. By the characteristic equation we obtain
\[
\begin{cases}
q(F_s)x_2=(s+a-1)x_2+sx_1+(a-1)x_2=s+(s+2a-2)x_2\\
q(F_s)x_3=(s+2)x_3+sx_1+2x_3=s+(s+4)x_3\\
q(F_s)x_4=sx_4+sx_1=sx_4+s.
\end{cases}
\]

Thus
\[
\begin{cases}
x_2=\frac{s}{q(F_s)-s-2a+2}\\
x_3=\frac{s}{q(F_s)-s-4}\\
x_4=\frac{s}{q(F_s)-s}.
\end{cases}
\]

From $q(F_s)>n+s-2$ and $s\leq (n+k-6)/2$, it follows that
\begin{align*}
q(F_s)&>(2s-k+6)+s-2\\
&=3s-k+4\\
&>2s+4\quad (since\, s-k>0)\\
&>2s.
\end{align*}
Thus we obtain $0<x_3<1$ and $0<x_4<1$.

Moreover, using $q(F_s)< 2n-2$ and $s\geq 2$, we get
\[
\begin{aligned}
x_2
&=\frac{s}{q(F_s)-s-2a+2} \\
&> \frac{s}{(2n-2)-s-2(n-2s+k-3)+2} \\
&= \frac{s}{3s-2k+6} \\
&> \frac{s}{3s+6} \\
&\ge \frac{1}{6}.
\end{aligned}
\]

Let the vertex set of $F_s$ be partitioned as $V(F_s)=V(K_s)\cup V(K_a)\cup V(K_3)\cup V(rK_1)$, where $V(K_s)=\{v_1,\dots,v_s\}$, $V(K_a)=\{u_1,\dots,u_a\}$, $V(K_3)=\{z_1,z_2,z_3\}$, and $V(rK_1)=\{w_1,\dots,w_r\}$. Choose \(X_0 \subseteq V(K_s)\) such that \(|X_0| = \delta\), and let \(T = V(K_s) \setminus X_0\), so \(|T| = h = s - \delta\). Choose \(D_0 \subseteq V(rK_1)\) such that \(|D_0| = \delta - k\), and let \(U = V(rK_1) \setminus D_0\), so \(|U| = h\). Without loss of generality, we may set \(T = \{v_1, v_2, \ldots, v_h\}\), \(D_0 = \{w_1, w_2, \ldots, w_{\delta-k}\}\), hence \(U = \{w_{\delta-k+1}, w_{\delta-k+2}, \ldots, w_{s-k}\}\).
Define the edge sets
\[
E_1 = \{v_i w_j \mid 1 \leq i \leq h, 1 \leq j \leq \delta - k\} \cup \{v_i z_l \mid 1 \leq i \leq h, 1 \leq l \leq 3\},
\]
and
\[
E_2 = \{u_i w_j \mid 1 \leq i \leq a, \delta - k + 1 \leq j \leq s - k\} \cup \{w_i w_j \mid \delta - k + 1 \leq i < j \leq s - k\}.
\]
Then we have $H\cong F_s+E_2-E_1$.

Thus
\begin{align*}
&\mathbf{x}^T (Q(H) - Q(F_s))\mathbf{x}\\
&= h a(x_4 + x_2)^2 + 2h(h-1)x_4^2 - h(\delta - k)(x_1 + x_4)^2 - 3h(x_1 + x_3)^2\\
&= h \left[ a(x_4 + x_2)^2 + 2(h-1)x_4^2 - (\delta - k)(1 + x_4)^2 - 3(1 + x_3)^2
 \right]\\
&>h\left[\frac{a}{36}+2(h-1)x_4^2-4\delta-12\right].
\end{align*}

If $a\ge 720\delta$, then $\frac{a}{36}+2(h-1)x_4^2-4\delta-12>0$. It remains to consider $a<720\delta$. Since $a=n-2s+k-3$, we have $s>\frac{n-720\delta-3}{2}$. As $n\ge 2160\delta+9$, this implies $s>n/3$ and $h=s-\delta>\frac{n}{2}-361\delta-2$. By $q(F_s)< 2n-2$ and $s>n/3$, we have $x_4=\frac{s}{q(F_s)-s}>\frac{s}{2n-2-s}>\frac{1}{6}$. Thus
{\allowdisplaybreaks\begin{center}\begin{align*}
&\frac{a}{36}+2(h-1)x_4^2-4\delta-12\\
>&2(h - 1) \left( \frac{1}{6} \right)^2 - 4\delta - 12\\
=&\frac{h-1}{18}-4\delta-12\\
>&\frac{1}{18} \left( \frac{n}{2} - 361\delta - 3 \right) - 4\delta - 12\\
=& \frac{n}{36} - \frac{433}{18}\delta - \frac{73}{6}\\
=&\frac{1}{36} \left(n-866\delta-438\right)\\
>&0.
\end{align*}
\end{center}}
Thus in all cases $\mathbf{x}^TQ(H)\mathbf{x}>\mathbf{x}^TQ(F_s)\mathbf{x}=q(F_s)$.
Consequently $q(H)>q(F_s)$. We complete the proof of Lemma \ref{lem4}.
\end{proof}

\begin{lem}\label{lem5}
Let $k\ge 1$, $\delta\ge k+2$, and $n\ge 2\delta-k+8$.
Then
       \begin{center}
        $q(K_{k+1}\vee\left(K_{n-\delta-4}\cup K_3\cup K_{\delta-k}\right))<q(K_{\delta}\vee(K_{n-2\delta+k-3}\cup K_{3}\cup(\delta-k)K_{1}))$.
       \end{center}
\end{lem}
\begin{proof}
Let $J=K_{k+1}\vee\left(K_{n-\delta-4}\cup K_3\cup K_{\delta-k}\right)$ and $H=K_{\delta}\vee(K_{n-2\delta+k-3}\cup K_{3}\cup(\delta-k)K_{1})$. Let $s=k+1$, $a=n-\delta-4$ and $b=\delta-k$. Then $b\geq2$. Let the vertex set of $J$ be partitioned as $V(J)=V(K_s)\cup V(K_a)\cup V(K_3)\cup V(K_b)$, where $V(K_s)=\{v_1,\dots,v_s\}$, $V(K_a)=\{u_1,\dots,u_a\}$, $V(K_3)=\{z_1,z_2,z_3\}$ and $V(K_b)=\{w_1,\dots,w_b\}$.
Let $\mathbf{x}$ be the Perron vector of $Q(J)$ corresponding to $q(J)$. By symmetry, $\mathbf{x}$ takes the same values on all vertices belonging to the same part. Thus we may let
\[
\begin{cases}
x_r=x_1=1\quad (r\in V(K_s))\\
x_r=x_2\quad (r\in V(K_a))\\
x_r=x_3\quad (r\in V(K_3))\\
x_r=x_4\quad (r\in V(K_b)).
\end{cases}
\]

Then by $Q(J)\mathbf{x}=q(J)\mathbf{x}$, we have
\[
\begin{cases}
q(J)x_2=(s+a-1)x_2+sx_1+(a-1)x_2\\
q(J)x_4=(s+b-1)x_4+sx_1+(b-1)x_4.
\end{cases}
\]

Thus we have
\[
\begin{cases}
\bigl(q(J)-s-2a+2\bigr)x_2=sx_1\\
\bigl(q(J)-s-2b+2\bigr)x_4=sx_1.
\end{cases}
\]

Together with $s+2a-2-(s+2b-2)=2(a-b)=2(n-2\delta+k-4)>0$, we obtain $x_2>x_4$. Choose $U \subseteq V(K_a)$ with $|U| = b - 1$. Without loss of generality, we may let $U = \{u_1, \ldots, u_{b-1}\}$, and hence $V(K_a) \setminus U = \{u_b, \ldots, u_a\}$. Define the edge set
\[
E_1 = \{w_i w_j \mid 1 \leq i < j \leq b\},
\]
and
\[
E_2 = \{u_i z_l \mid 1 \leq i \leq b-1, 1 \leq l \leq 3\} \cup \{u_i w_j \mid 1 \leq i \leq b-1, 1 \leq j \leq b\}.
\]
Then we have $H\cong J+E_2-E_1$. Thus
$$
\begin{aligned}
&\mathbf{x}^T\bigl(Q(H)-Q(J)\bigr)\mathbf{x}\\
&\quad
=b(b-1)(x_2+x_4)^2+3(b-1)(x_2+x_3)^2
   -\binom{b}{2}(2x_4)^2\\
&\quad
=(b-1)\left[
b\bigl((x_2+x_4)^2-2x_4^2\bigr)+
3(x_2+x_3)^2
\right],
\end{aligned}
$$
where $(x_2+x_4)^2-2x_4^2=x_2^2+2x_2x_4-x_4^2>0$ from $x_2>x_4$. Hence
\begin{center}
$q(H)\geq \mathbf{x}^TQ(H)\mathbf{x}>\mathbf{x}^TQ(J)\mathbf{x}=q(J)$.
\end{center}

We complete the proof of Lemma \ref{lem5}.
\end{proof}

\begin{lem}\label{lem6}
Let $k\geq 1$, $\delta\geq k+3$, and $n \ge \left\lfloor \frac{\delta^3 + 3\delta^2 + 5\delta + 9}{2} \right\rfloor + 1$. Let $s$ be an integer with $k+2\leq s\leq \delta-1$. Let $p=\delta+1-s$ and $r=s-k$.
Then
\begin{center}
$q(K_s\vee(K_{n-s-rp-3}\cup K_3\cup rK_p))<q(K_{\delta}\vee(K_{n-2\delta+k-3}\cup K_{3}\cup(\delta-k)K_{1}))$.
\end{center}
\end{lem}
\begin{proof}
Let $F_{s,p}= K_s\vee\left(K_{n-s-rp-3}\cup K_3\cup rK_p\right)$ and $H=K_{\delta}\vee(K_{n-2\delta+k-3}\cup K_{3}\cup(\delta-k)K_{1})$. Let $a=n-s-rp-3$ and $m=s+a=n-rp-3$. Since $r=s-k$ and $p=\delta+1-s$, if $D=\delta-k$, then $p=D+1-r$. And clearly we obtain $2\leq r\leq D-1$ from $k+2\leq s\leq \delta-1$. Hence
$$
        rp=r(D+1-r)\geq D+1=\delta-k+1.
$$
Therefore
$$
     m=n-rp-3\leq n-\delta+k-4.
$$

We first prove that $q(F_{s,p})<2m$. Suppose to the contrary that $q(F_{s,p})\geq 2m$. Let $\mathbf{x}$ be the Perron vector
of $Q(F_{s,p})$.  By symmetry, $\mathbf{x}$ takes the same value (say $x_1$, $x_2$, $x_3$ and $x_4$) on the vertices of $K_s$, $K_a$, $K_3$ and $rK_p$, where $x_1=1$. Then by $Q(F_{s,p})\mathbf{x}=q(F_{s,p})\mathbf{x}$, we have
\[
\begin{cases}
q(F_{s,p})x_2=(s+a-1)x_2+sx_1+(a-1)x_2 \\
q(F_{s,p})x_3=(s+2)x_3+sx_1+2x_3 \\
q(F_{s,p})x_4=(s+p-1)x_4+sx_1+(p-1)x_4.
\end{cases}
\]
Hence
\[
\begin{cases}
x_2=\frac{s}{q(F_{s,p})-(s+2a-2)} \\
x_3=\frac{s}{q(F_{s,p})-(s+4)} \\
x_4=\frac{s}{q(F_{s,p})-(s+2p-2)}.
\end{cases}
\]

Since $q(F_{s,p})\ge 2m=2(s+a)$, it implies
\[\begin{cases}
        x_2&\le\frac{s}{s+2}\\
        x_3&\le\frac{s}{2m-s-4}\\
        x_4&\le\frac{s}{2m-s-2p+2}.
\end{cases}\]

For any vertex $v\in V(K_s)$, we have
 \begin{center}
 $q(F_{s,p})x_v=q(F_{s,p})=n+s-2+a x_2+3x_3+rp\,x_4$.
 \end{center}
Thus
\begin{center}
$q(F_{s,p})\leq m+rp+s+1+\frac{as}{s+2}
  +\frac{3s}{2m-s-4}
  +\frac{rp\,s}{2m-s-2p+2}$
\end{center}

Since $s,p,r\leq\delta$ and $rp\leq\delta^2$ we have $a=n-s-rp-3\geq n-\delta^2-\delta-3$.
For $n > \frac{1}{2}(\delta^3 + 3\delta^2 + 5\delta + 9)$, this gives
$2(n-\delta^2-\delta-3) > (\delta+1)(\delta^2+3)$. Since $s+2\le \delta+1$, we have
\[
\frac{2a}{s+2}
\ge \frac{2(n-\delta^2-\delta-3)}{s+2}
\ge \frac{2(n-\delta^2-\delta-3)}{\delta+1}
> \delta^2+3
\ge rp+3.
\]
Moreover, by $m=n-rp-3\geq n-\delta^2-3$ and $n > \frac{1}{2}(\delta^3+3\delta^2+ 5\delta+9)$ we have
$$
        \frac{3s}{2m-s-4}<1,
        \qquad
        \frac{rp\,s}{2m-s-2p+2}<1.
$$
Thus
$$
\begin{aligned}
2m&-\left(m+rp+s+1+\frac{as}{s+2}+\frac{3s}{2m-s-4}+\frac{rp\,s}{2m-s-2p+2}\right)\\
&=\frac{2a}{s+2}-rp-1-\frac{3s}{2m-s-4}-\frac{rp\,s}{2m-s-2p+2}\\
&>0
\end{aligned}
$$
Thus $q(F_{s,p})$ is strictly smaller than $2m$, contradicting the assumption $q(F_{s,p})\geq 2m$. Since $H$ contains $K_{n-\delta+k-3}$ as a proper subgraph, we have $q(H)>2(n-\delta+k-4)$. Hence we obtain
\begin{center}
$q(F_{s,p})<2m\leq 2(n-\delta+k-4)<q(H)$.
\end{center}
This proves the Lemma \ref{lem6}.
\end{proof}
\section{The Proof of Main result}
\begin{proof}
Suppose to the contrary that $G$ is not $k$-factor-critical. Since $G$ is a $(k+1)$-connected graph of order $n \equiv k \pmod 2$, its minimum degree satisfies $\delta \geq k+1$. According to Lemma \ref{lem1}, there exists a subset $S \subseteq V(G)$ with $|S| = s \ge k$ such that $o(G-S) \geq s - k + 1$. Note that $n \equiv k \pmod 2$ implies $s - k \equiv o(G-S) \pmod 2$. Hence, we have $o(G-S) \geq s - k + 2$. If $s = k$, then $S$ is a vertex set of size $k$, contradicting the $(k+1)$-connectivity of $G$. Thus, $s \geq k + 1$. By Lemma \ref{lem2}, since $G$ is fractional $k$-factor-critical, we have $i(G-S) \leq s - k$.
Let $o(G-S) = r$, and let $C_1, C_2, \ldots, C_r$ be the odd components of $G-S$ with $|C_i| = c_i$ for $1 \leq i \leq r$. Without loss of generality, we assume that $c_1 \leq c_2 \leq \cdots \leq c_r$. Let $R$ be the union of all even components of $G-S$. We claim that $c_{s-k+1} \geq 3$. Otherwise, if $c_{s-k+1} = 1$, then $c_1 = c_2 = \cdots = c_{s-k+1} = 1$, implying that $G-S$ contains at least $s-k+1$ isolated vertices. Thus, $i(G-S) \geq s - k + 1$, which contradicts $i(G-S) \leq s - k$. Consequently, we have $c_i \geq 3$ for $s-k+1 \leq i \leq r$, and $c_j \geq 1$ for $1 \leq j \leq s-k$. To apply Lemma \ref{lem3}, we group the components of $G-S$ into exactly $s-k+2$ parts by defining
$$
n_1 = \sum_{i=s-k+2}^r c_i + |R|, \quad n_2 = c_{s-k+1}, \quad \ldots, \quad n_{s-k+2} = c_1.
$$
Clearly we have $n_1 \geq n_2 \geq \cdots \geq n_{s-k+2}$. It is straightforward to check that $n_2\geq3$ and $\sum_{j=1}^{s-k+2}n_j=n-s$. Hence, we have $n \geq 2s-k+6$. Now we construct a graph $F = K_s \vee (K_{n_1} \cup K_{n_2} \cup \cdots \cup K_{n_{s-k+2}})$. Clearly, $G$ is a spanning subgraph of $F$. Since $G$ is connected, we have $q(G) \leq q(F)$, with equality if and only if $G\cong F$. Let $H=K_{\delta} \vee (K_{n-2\delta+k-3} \cup K_3 \cup (\delta - k)K_1)$. We now distinguish three cases according to the value of $s$.

\textbf{Case 1. $s\geq\delta + 1$.}\par
Apply Lemma \ref{lem3} with $p=1$ and $t=s-k+2$, we obtain
\begin{equation}
q(F)\leq q(K_s \vee (K_{n-2s+k-3}\cup K_3\cup (s-k)K_1)=q(F_s),\tag{3.1}\label{eq2}
\end{equation}
where equality holds only when
\[
(n_1,n_2,\ldots,n_{s-k+2})=(n-2s+k-3,3,1,\ldots,1).
\]
Since $n \ge 2s-k+6$, we have $s \le (n+k-6)/2$. Note that $s \ge \delta + 1$. By Lemma \ref{lem4}, since $n>2160\delta + 9$ we obtain $q(F_s)<q(H)$. Together with $q(G) \le q(F)$, this yields $q(G) < q(H)$, which contradicts the assumption that $q(G) \ge q(H)$. Hence this case is impossible.

\textbf{Case 2. $s=\delta$.}\par
From \eqref{eq2} we have $q(F) \le q(H)$ since $s=\delta$
where equality holds only when
\[
(n_1,n_2,\ldots,n_{\delta-k+2})=(n-2\delta+k-3,3,1,\ldots,1).
\]
Together with $q(G)\le q(F)$ and the condition $q(G)\ge q(H)$, it follows that
\[
q(G)=q(F)=q(H).
\]
Thus this implies $G\cong F\cong H$.

\textbf{Case 3. $k+1\leq s\leq\delta-1$.}\par
Since the minimum degree of $G$ is $\delta$, every component of $G-S$ has order at least $\delta+1-s$ set $p=\delta+1-s$. If $s=k+1$, then $p=\delta-k$. Lemma \ref{lem3} gives
\[
q(F)\le q\bigl(K_{k+1}\vee (K_{n-\delta-4}\cup K_3\cup K_{\delta-k})\bigr).
\]
Recall that $q\bigl(K_{k+1}\vee (K_{n-\delta-4}\cup K_3\cup K_{\delta-k})\bigr) < q(H)$ from Lemma \ref{lem5} whenever $n\ge 2\delta-k+8$. Together with $q(G)\le q(F)$, we get $q(G)<q(H)$, which contradicts the assumption that $q(G)\ge q(H)$.

Now suppose $k+2\le s\leq\delta-1$. Let $r=s-k$ and $p=\delta+1-s$. We could obtain
\[
q(F)\le q\bigl(K_s\vee (K_{n-s-rp-3}\cup K_3\cup rK_p)\bigr)
\]
by Lemma \ref{lem3}. Under the condition $n > \frac{1}{2}(\delta^3 + 3\delta^2 + 5\delta + 9)$, we have that the right-hand side is smaller than $q(H)$ by Lemma \ref{lem6}. Hence $q(G)<q(H)$, contradicting the assumption that $q(G)\ge q(H)$. Thus this case is impossible.
\end{proof}
	
	\bibliographystyle{unsrt}
	
\end{document}